\documentclass[11pt,a4paper]{article}
\usepackage[T1]{fontenc}
\usepackage[utf8]{inputenc}
\usepackage{lmodern}
\usepackage[margin=28mm,top=26mm,bottom=27mm]{geometry}
\usepackage{amsmath,amssymb,amsthm,mathtools}
\usepackage{microtype}
\usepackage{hyperref}
\usepackage{enumitem}
\hypersetup{colorlinks=true,linkcolor=black,citecolor=blue,urlcolor=blue}
\allowdisplaybreaks[1]
\setlist[itemize]{leftmargin=2.1em,topsep=3pt,itemsep=2pt}
\newtheorem{theorem}{Theorem}[section]
\newtheorem{lemma}[theorem]{Lemma}
\newtheorem{proposition}[theorem]{Proposition}
\newtheorem{corollary}[theorem]{Corollary}
\newtheorem{remark}[theorem]{Remark}
\newcommand{\R}{\mathbb R}
\newcommand{\E}{\mathbb E}
\newcommand{\PP}{\mathbb P}

\newcommand{\cF}{\mathcal F}
\newcommand{\dd}{\,\mathrm d}
\newcommand{\norm}[1]{\lVert #1\rVert}

\title{\bfseries Gaussian Bounds for Reflected Diffusions}
\author{Carles Rovira\\[4pt]
\small Departament de Matem\`atiques i Inform\`atica,
 Universitat de Barcelona\\
\small Gran Via 585, 08007 Barcelona, Spain}
\date{December 2026}
\begin{document}
\maketitle
\vspace{-1.5em}
\begin{abstract}
We establish two-sided Gaussian bounds for the transition density of a one-dimensional reflected stochastic differential equation. After a Lamperti change of scale, the problem reduces to a full-line diffusion with unit diffusion coefficient and a drift that may jump at zero. The Malliavin derivative of the solution contains an exponential local-time factor at zero. A Clark--Ocone representation yields uniform two-sided bounds on the Nourdin--Viens conditional Stein kernel, from which the Gaussian density inequalities follow.
\end{abstract}

\smallskip
\noindent\textbf{Mathematics Subject Classification (2020):}
60H07 $\cdot$ 60H10 $\cdot$ 60J55 $\cdot$ 60J60.

\smallskip
\noindent\textbf{Keywords:}
reflected stochastic differential equations;
Gaussian density bounds;
Nourdin--Viens formula;
Malliavin calculus;
local time;
Lamperti transform.

\section{Introduction}
For $x\geq0$ consider the reflected stochastic differential equation (RSDE)
\begin{equation}\label{eq:rsde}
 X_t^x=x+\int_0^t b(X_r^x)\dd r+\int_0^t\sigma(X_r^x)\dd W_r+L_t^x,
 \qquad X_t^x\geq0.
\end{equation}
Here $W$ is a standard Brownian motion, $(\cF_t)_{t\geq0}$ is its completed natural filtration, and $L^x$ is the Skorohod regulator: a continuous nondecreasing adapted process starting at zero that satisfies $\int_0^\infty X_r^x\,\dd L_r^x=0$ almost surely. Existence and uniqueness follow from standard results on the Skorohod problem; see \cite{LepingleMarois1987}. Reflected SDEs on the half-line arise naturally in mathematical finance, queueing theory, and mathematical biology.
Our goal is to establish two-sided Gaussian bounds for $p_t(x,\cdot)$, the density of the solution $X_t^x$, using the Nourdin--Viens density formula~\cite{NourdinViens2009}.

The problem of obtaining explicit bounds on transition densities of diffusion processes has been studied by various methods. Via Malliavin calculus, Kohatsu-Higa~\cite{KohatsuHiga2003} establishes lower bounds for densities of uniformly elliptic Wiener functionals. Nourdin and Viens~\cite{NourdinViens2009} derive density formulas and two-sided Gaussian bounds from uniform estimates on the conditional Stein kernel. For diffusions with irregular drift, Kohatsu-Higa and Makhlouf~\cite{KohatsuMakhlouf2013} obtain upper and lower density bounds for functionals of SDEs with bounded measurable drift by combining Girsanov's theorem, an It\^o--Taylor expansion and Malliavin calculus techniques.

Our approach relies on Malliavin calculus and the differentiability of the solutions of the equation. In the reflected setting, L\'epingle, Nualart and Sanz~\cite{Lepingle1989} establish Malliavin differentiability and derivative representations. However, the resulting derivative representation is not directly amenable to the Nourdin--Viens method.

A common strategy for the reflected case is to apply the Lamperti change of scale $H(x)=\int_0^x\dd u/\sigma(u)$, which transforms the RSDE into one with unit diffusion coefficient, and then to extend the drift across the origin via Tanaka's formula. This extension may have a jump at the origin, except when the boundary compatibility condition $2b(0)=\sigma(0)\sigma'(0)$ holds. The proof presented here covers both cases, with or without a jump at the origin.

After the Lamperti change of scale the equation has unit diffusion coefficient, which makes this method directly applicable. We use the explicit Malliavin derivative formulas of Ba\~nos, Duedahl, Meyer-Brandis and Proske~\cite{Banos2017}, which express the derivative in terms of local-time integrals, to derive two-sided Gaussian bounds from uniform two-sided control of the conditional Stein kernel. The jump in the extended drift introduces a local-time term into the Malliavin derivative of the unfolded diffusion; we overcome this difficulty by bounding the conditional exponential moments of the local time at zero via Brownian-bridge estimates and a Girsanov change of bridge measure. Finally, we transfer the density bounds obtained for the rescaled equation back to the original RSDE.

The paper is organized as follows. Section~\ref{sec:NVmethod} recalls the Nourdin--Viens density formula and establishes the Clark--Ocone representation used throughout. Section~\ref{sec:lamperti} introduces the Lamperti change of scale and applies Tanaka's formula to obtain a full-line SDE with additive noise. Section~\ref{sec:Zanalysis} carries out the Malliavin analysis of the new process: the derivative formula with its local-time factor, the bridge moment estimates, and the two-sided bound on the Stein kernel. Section~\ref{sec:main} assembles these ingredients to prove Theorem~\ref{thm:main}.

\section{Main result}
Throughout, assume
\begin{equation}\label{eq:ass}
 b\in C_b^1([0,\infty)),\quad \sigma\in C_b^2([0,\infty)),\quad
 0<\underline\sigma\leq\sigma(u)\leq\overline\sigma<\infty
 \quad(u\geq0).
\end{equation}

For $t>0$ define
\[
 g_t(u)=\frac1{\sqrt{2\pi t}}\exp\!\left(-\frac{u^2}{2t}\right),\qquad
 K_t(x,y)=g_t(y-x)+g_t(y+x).
\]

The following theorem gives two-sided Gaussian bounds for the transition density of~\eqref{eq:rsde}.
\begin{theorem}\label{thm:main}
Under \eqref{eq:ass}, for every $T>0$ and every $x\geq0$, the law of $X_t^x$ has no atom at zero and possesses a transition density $p_t(x,\cdot)$. There are positive constants $m_T,M_T,\kappa_T,\nu_T$, depending only on $T$ and the coefficient bounds in \eqref{eq:ass}, such that
\begin{equation}\label{eq:main}
 m_TK_{\kappa_Tt}(x,y)\leq p_t(x,y)\leq M_TK_{\nu_Tt}(x,y),
 \qquad\text{for a.e.\ }y\geq0,\quad0<t\leq T.
\end{equation}
\end{theorem}

The constants $m_T,M_T,\kappa_T,\nu_T$ depend on $T$ and the coefficient bounds $\underline\sigma,\overline\sigma,\|b\|_{C^1},\|\sigma\|_{C^2}$ appearing in~\eqref{eq:ass}, but are uniform in the initial position $x\geq0$ and in $t\in(0,T]$. In particular, the lower bound establishes the strict positivity of the density for all positive times.

\section{The Nourdin--Viens density formula}
\label{sec:NVmethod}

The two-sided Gaussian density bounds of Theorem~\ref{thm:main} are derived from a result of Nourdin and Viens. For a centered $F\in\mathbb{D}^{1,2}$ whose law has a density $p_F$, consider the conditional Stein kernel
\[
 G(r)=\E\bigl[\langle DF,-DL^{-1}F\rangle_{L^2([0,t])}\mid F=r\bigr],
\]
where $L=-\delta D$ is the Ornstein--Uhlenbeck generator on the Wiener space and $L^{-1}$ its pseudo-inverse on the orthogonal complement of constants. By \cite[Corollary~3.5]{NourdinViens2009}, if $0<c_1\leq G(r)\leq c_2<\infty$ for $p_F$-almost every $r$, then
\begin{equation}\label{eq:NVCor}
 \frac{\E|F|}{2c_2}\,e^{-r^2/(2c_1)}
 \leq p_F(r)\leq
 \frac{\E|F|}{2c_1}\,e^{-r^2/(2c_2)},
 \quad\text{for a.e.\ }r\in\R.
\end{equation}
Integrating over $\R$ and using $\int_\R p_F\,\dd r=1$ yields $\frac{2c_1}{\sqrt{2\pi c_2}}\leq\E|F|\leq\frac{2c_2}{\sqrt{2\pi c_1}}$. Substituting back into~\eqref{eq:NVCor},
\[
 \frac{c_1}{c_2\sqrt{2\pi c_2}}\,e^{-r^2/(2c_1)}
 \leq p_F(r)\leq
 \frac{c_2}{c_1\sqrt{2\pi c_1}}\,e^{-r^2/(2c_2)},
 \quad\text{for a.e.\ }r\in\R.
\]
Two-sided Gaussian density bounds thus reduce entirely to two-sided pointwise bounds on the conditional Stein kernel $G$.

The key step is to express $\langle DF,-DL^{-1}F\rangle_{L^2([0,t])}$ in terms of the Clark--Ocone integrand $v_s=\E[D_sF\mid\cF_s]$. Without conditioning on $F$, the identity
\begin{equation}\label{eq:SteinUncond}
 \E\bigl[\langle DF,-DL^{-1}F\rangle_{L^2([0,t])}\bigr]
 =\E\!\left[\int_0^tD_sF\,v_s\,\dd s\right]
\end{equation}
is an immediate consequence of Clark--Ocone and It\^o's isometry; see \cite[Proposition~1.3.1]{Nualart2006} and \cite[eq.~(3.15)]{NourdinViens2009}. To bound $G$ pointwise via the two-sided estimates of Corollary~\ref{cor:D}, we need the conditioned counterpart of~\eqref{eq:SteinUncond}, which is the content of the following lemma.

\begin{lemma}\label{lem:CO}
Let $F\in\mathbb D^{1,2}$ be centered and $\cF_t$-measurable, where $(\cF_s)_{s\geq0}$ is the completed natural filtration of the Brownian motion, and suppose its law has a density $p_F$. Define $v_s=\E[D_sF\mid\cF_s]$. Then
\begin{equation}\label{eq:SteinCO}
 \E\bigl[\langle DF,-DL^{-1}F\rangle_{L^2([0,t])}\mid F\bigr]
 =\E\!\left[\int_0^tD_sF\,v_s\dd s\,\middle|\,F\right]\quad\text{a.s.}
\end{equation}
\end{lemma}
\begin{proof}
Clark--Ocone \cite[Proposition~1.3.14]{Nualart2006} gives $F=\int_0^t v_s\dd W_s$. It\^o's isometry implies
$\E\int_0^t v_s^2\dd s=\E F^2<\infty$. Let $\psi\in C_c^\infty(\R)$, the space of infinitely differentiable functions on $\R$ with compact support, and choose
\[\varphi(r)=\int_{-\infty}^r\psi(u)\dd u.\]
Then $\varphi$ and $\varphi'$ are bounded and smooth, and $\varphi'=\psi$. In particular, $\varphi(F)\in\mathbb D^{1,2}$ by \cite[Proposition~1.2.3]{Nualart2006}, with chain-rule derivative $D_s\varphi(F)=\varphi'(F)D_sF=\psi(F)D_sF$. Adapted It\^o--Skorohod duality \cite[Proposition~1.3.1]{Nualart2006} and the chain rule yield
\begin{align}
 \E[\varphi(F)F]
 &=\E\!\left[\int_0^t v_sD_s\varphi(F)\dd s\right]
 =\E\!\left[\varphi'(F)\int_0^tD_sF\,v_s\dd s\right].\label{eq:CO1}
\end{align}
The Malliavin integration-by-parts formula for the Ornstein--Uhlenbeck generator $L=-\delta D$ \cite[eq.~(3.15)]{NourdinViens2009} is
\begin{equation}\label{eq:CO2}
 \E[\varphi(F)F]=\E[\varphi'(F)\langle DF,-DL^{-1}F\rangle_{L^2([0,t])}].
\end{equation}
Let
\[
 h(r)=\E\!\left[\langle DF,-DL^{-1}F\rangle_{L^2([0,t])}
 -\int_0^tD_sFv_s\dd s\,\middle|\,F=r\right].
\]
Equations \eqref{eq:CO1}--\eqref{eq:CO2} imply
$\int_\R\psi(r)h(r)p_F(r)\dd r=0$ for \emph{every} $\psi\in C_c^\infty(\R)$. As the product $hp_F$ is integrable, it vanishes almost everywhere. Hence $h(F)=0$ a.s., proving \eqref{eq:SteinCO}.
\end{proof}

\section{Lamperti change of scale}\label{sec:lamperti}

A direct Malliavin calculus treatment of the original RSDE~\eqref{eq:rsde} would produce a Malliavin derivative with terms that are difficult to control. Inspired by the approach of \'Etor\'e~\cite{Etore2006}, who applies the Lamperti change of scale to reduce one-dimensional diffusions with discontinuous coefficients to unit-diffusion processes, we apply the same transformation here. After the Lamperti change of scale $V_t=H(X_t^x)$, the transformed process is amenable to the Nourdin--Viens approach.

\subsection{The Lamperti change of scale}
Define the Lamperti map and its inverse
\[
 H(x)=\int_0^x\frac{\dd u}{\sigma(u)},\qquad J=H^{-1},\qquad x\geq0.
\]
Under \eqref{eq:ass}, $H$ is an increasing $C^3$ diffeomorphism of the half-line onto itself, and
\begin{equation}\label{eq:bi}
 \frac{|y-x|}{\overline\sigma}\leq|H(y)-H(x)|
 \leq\frac{|y-x|}{\underline\sigma},\qquad x,y\geq0.
\end{equation}
Furthermore,
\begin{equation}\label{eq:Jprime}
 J'(v)=\sigma(J(v)),\qquad J''(v)=\sigma'(J(v))\sigma(J(v)).
\end{equation}
Put
\begin{equation}\label{eq:alpha}
 \alpha(v)=\left(\frac b\sigma-\frac12\sigma'\right)(J(v)),
 \qquad v\geq0.
\end{equation}
It\^o's formula for $V_t=H(X_t^x)$ gives, with $V_0=H(x)$,
\begin{align*}
 \dd V_t
 &=H'(X_t^x)\dd X_t^x+\tfrac12H''(X_t^x)\sigma(X_t^x)^2\dd t\\
 &=\left(\frac{b(X_t^x)}{\sigma(X_t^x)}-\frac12\sigma'(X_t^x)\right)\dd t
 +\dd W_t+\frac1{\sigma(X_t^x)}\dd L_t^x\\
 &=\alpha(V_t)\dd t+\dd W_t+\frac1{\sigma(J(V_t))}\dd L_t^x.
\end{align*}
Since $\dd L^x$ is supported by $\{X^x=0\}$, its coefficient is $1/\sigma(0)$ on that support. Differentiation of \eqref{eq:alpha} shows
\[
 \alpha'(v)=\left(b'-\frac{b\sigma'}\sigma-\frac12\sigma\sigma''\right)(J(v)),
 \qquad \norm{\alpha}_\infty\leq D,\quad \norm{\alpha'}_\infty\leq K,
\]
where $D,K$ depend only on the bounds imposed in \eqref{eq:ass}.

Set $a=\alpha(0)$ and define the odd extension
\begin{equation}\label{eq:beta}
 \beta(z)=\begin{cases}
 \alpha(z),&z>0,\\-\alpha(-z),&z<0,\\0,&z=0.
 \end{cases}
 \qquad \norm\beta_\infty\leq D.
\end{equation}
For $z\ne0$ we have $\beta'(z)=\alpha'(|z|)$; the jump at zero is $2a$. Consequently,
\[
 \beta'=\alpha'(|\cdot|)+2a\delta_0
 \quad\text{in the sense of distributions}.
\]
Let $Z^z$ solve
\begin{equation}\label{eq:Z}
 Z_t^z=z+\int_0^t\beta(Z_r^z)\dd r+W_t,\qquad z\in\R.
\end{equation}
Existence of a strong solution and pathwise uniqueness for the bounded measurable drift $\beta$ follow from \cite{KrylovRockner2005}.

The next proposition establishes the law equivalence between $X^x$ and the new process.
\begin{proposition}\label{prop:foldlaw}
Under assumption~\eqref{eq:ass},
\begin{equation}\label{eq:foldlaw}
 (X_t^x)_{t\geq0}\ \stackrel{\mathrm{law}}=\
 \bigl(J(|Z_t^{H(x)}|)\bigr)_{t\geq0}.
\end{equation}
\end{proposition}
\begin{proof}
Fix $z=H(x)\geq0$ and put $Y_t=|Z_t^z|$. We use symmetric semimartingale local time, normalized by the occupation formula
\begin{equation}\label{eq:occupation}
 \int_0^t f(Z_r^z)\dd r=\int_\R f(v)L_t^v(Z^z)\dd v
\end{equation}
for bounded Borel $f$. Since $Z^z$ is a continuous semimartingale, Tanaka's formula applies to give $Y_t=|Z_t^z|$:
\[
 Y_t=z+\int_0^t\operatorname{sgn}(Z_r^z)\,\beta(Z_r^z)\dd r
 +\int_0^t\operatorname{sgn}(Z_r^z)\dd W_r+L_t^0(Z^z).
\]
Taking $f=\mathbf{1}_{\{0\}}$ in \eqref{eq:occupation} gives $\int_0^t\mathbf{1}_{\{0\}}(Z_r^z)\,\dd r=0$ almost surely, so $\{r:Z_r^z=0\}$ has zero Lebesgue measure almost surely. Therefore $\operatorname{sgn}(Z_r^z)\beta(Z_r^z)=\alpha(|Z_r^z|)$ for Lebesgue-a.e. $r$, almost surely. By L\'evy's characterization the process
\[
 \widetilde W_t=\int_0^t\operatorname{sgn}(Z_r^z)\dd W_r
\]
is a standard Brownian motion. Thus
\[
 \dd Y_t=\alpha(Y_t)\dd t+\dd\widetilde W_t+\dd L_t^0(Z^z),
 \quad Y_t\geq0.
\]
The process $L_t^0(Z^z)$ is nondecreasing and the random Stieltjes measure $\dd L_t^0(Z^z)$ is concentrated on the closed set $\{t:Z_t^z=0\}=\{t:Y_t=0\}$, i.e.\ $\int_0^\infty \mathbf{1}_{\{Z_r^z\ne0\}}\,\dd L_r^0(Z^z)=0$ a.s.\ (see \cite[Chapter~VI]{RevuzYor}).

Using \eqref{eq:Jprime}, It\^o's formula applied to $\widehat X_t=J(Y_t)$ gives
\begin{align}
 \dd\widehat X_t={}&\sigma(J(Y_t))\alpha(Y_t)\dd t
 +\sigma(J(Y_t))\dd\widetilde W_t
 +\sigma(J(Y_t))\dd L_t^0(Z^z)\nonumber\\
 &+\frac12\sigma'(J(Y_t))\sigma(J(Y_t))\dd t\nonumber\\
 ={}&b(\widehat X_t)\dd t+\sigma(\widehat X_t)\dd\widetilde W_t
 +\sigma(\widehat X_t)\dd L_t^0(Z^z).
 \label{eq:Xhat}
\end{align}
Set
\[
 \widehat L_t=\int_0^t\sigma(\widehat X_s)\dd L_s^0(Z^z)
 =\sigma(0)L_t^0(Z^z).
\]
Then $\widehat X\geq0$, $\widehat L$ is continuous and nondecreasing, and
$\int_0^\infty\widehat X_s\dd\widehat L_s=0$ because $\dd L^0(Z^z)$ is supported on $\{Z^z=0\}=\{\widehat X=0\}$. Equation \eqref{eq:Xhat} is exactly \eqref{eq:rsde}, driven by $\widetilde W$ and started from $x$. By weak existence and pathwise uniqueness, uniqueness in law holds for the reflected equation; therefore \eqref{eq:foldlaw} follows.
\end{proof}

\section{Analysis of the diffusion \texorpdfstring{$Z$}{Z}}
\label{sec:Zanalysis}

\subsection{The Malliavin derivative}\label{sec:Malliavin}

The following proposition gives an explicit formula for the Malliavin derivative of $Z_t^z$.
\begin{proposition}\label{prop:Ds}
Let $Z^z$ be the solution of~\eqref{eq:Z}. For every $t>0$ and $z\in\R$, $Z_t^z\in\mathbb{D}^{1,2}$ and
\begin{equation}\label{eq:Ds}
 D_sZ_t^z=\exp\!\left\{\int_s^t\alpha'(|Z_r^z|)\dd r
 +2a\bigl(L_t^0(Z^z)-L_s^0(Z^z)\bigr)\right\}>0,
 \quad\text{for a.e. }s\in[0,t].
\end{equation}
\end{proposition}
\begin{proof}
By \cite[Theorem~3.1]{Banos2017}, $Z_t^z\in\mathbb{D}^{1,2}$. Moreover, \cite[Proposition~3.2]{Banos2017} provides the following representation of its Malliavin derivative:
\begin{equation}\label{eq:Banos}
 D_sZ_t^z=\exp\!\left\{-\int_s^t\!\int_\R
 \beta(v)L^{Z^z}(\dd r,\dd v)\right\}.
\end{equation}
For a time-independent, locally square-integrable drift the identity
\cite[Lemma~2.11, (2.8)]{Banos2017} states that, if $\Phi$ is a primitive of $\beta$,
\begin{equation}\label{eq:generalizedIto}
 -\int_s^t\!\int_\R\beta(v)L^{Z^z}(\dd r,\dd v)
 =2\bigl(\Phi(Z_t^z)-\Phi(Z_s^z)\bigr)
 -2\int_s^t\beta(Z_r^z)\dd Z_r^z,
\end{equation}
where the stochastic integral is an It\^o integral. Since $\beta$ is bounded and odd,
\[
 \Phi(u):=\int_0^u\beta(v)\dd v
\]
is a Lipschitz, even function.

For $u\neq0$ the derivative is $\Phi'(u)=\beta(u)=\operatorname{sgn}(u)\,\alpha(|u|)$, and $\Phi'$ has a jump of size $2a$ at $u=0$. Indeed,
\[
 \Phi'(0^+)-\Phi'(0^-)
 =\lim_{u\downarrow0}\alpha(u)-\lim_{u\uparrow0}(-\alpha(-u))=a-(-a)=2a.
\]
Outside the origin $\Phi''(u)=\frac{\dd}{\dd u}[\operatorname{sgn}(u)\alpha(|u|)]=\alpha'(|u|)$. The jump of $\Phi'$ at zero contributes a point mass of size $2a$ to the second distributional derivative. Thus
\[
 \Phi''(\dd u)=\alpha'(|u|)\,\dd u+2a\,\delta_0(\dd u).
\]
The smooth part has density $|\alpha'(|u|)|\leq K$ and the singular part is a single point mass, so $\Phi''$ is a locally finite signed measure.

Applying the generalized It\^o--Tanaka formula \cite[Theorem~VI.1.5]{RevuzYor} and the occupation formula~\eqref{eq:occupation} gives
\begin{eqnarray}
 \Phi(Z_t^z)-\Phi(Z_s^z)&=&\int_s^t\beta(Z_r^z)\dd Z_r^z
 +\tfrac12\int_\R L_{[s,t]}^u(Z^z)\,\Phi''(\dd u)
 \nonumber\\
&=&\int_s^t\beta(Z_r^z)\dd Z_r^z
 +\frac12\int_s^t\alpha'(|Z_r^z|)\dd r
 +a\bigl(L_t^0(Z^z)-L_s^0(Z^z)\bigr).
 \label{eq:Vito}
\end{eqnarray}
Substituting \eqref{eq:Vito} into \eqref{eq:generalizedIto} gives
\[
 -\int_s^t\!\int_\R\beta(v)L^{Z^z}(\dd r,\dd v)
 =\int_s^t\alpha'(|Z_r^z|)\dd r
 +2a\bigl(L_t^0(Z^z)-L_s^0(Z^z)\bigr),
\]
which, together with \eqref{eq:Banos}, establishes \eqref{eq:Ds}.
\end{proof}

The following corollary gives pathwise two-sided bounds on $D_sZ_t^z$.
\begin{corollary}\label{cor:pathwise}
For every $T>0$, $t\in(0,T]$, $z\in\R$ and almost every $s\in[0,t]$, almost surely,
\begin{equation}\label{eq:pathwise}
 e^{-KT-2|a|L_t^0(Z^z)}\leq D_sZ_t^z
 \leq e^{KT+2|a|L_t^0(Z^z)}.
\end{equation}
\end{corollary}
\begin{proof}
It follows from~\eqref{eq:Ds} together with $\|\alpha'\|_\infty\leq K$ and the monotonicity of local time.
\end{proof}
When $a\ne0$, these are random bounds; when $a=0$ the local-time term vanishes from \eqref{eq:Ds} and the bounds become deterministic. In the next section we derive uniform bounds for their conditional expectations.

\subsection{Uniform local-time moments for diffusion bridges}

The following lemma provides uniform bounds on the conditional exponential moments of the local time at zero.
\begin{lemma}\label{lem:bridge}
Let $\beta$ be given by \eqref{eq:beta}, with $\norm\beta_\infty\leq D$, $\norm{\alpha'}_\infty\leq K$, and $a=\alpha(0)$. For every $T>0$ and $\theta\geq0$ there is a finite constant $C_{T,\theta}$, depending only on $T,\theta,D,K,|a|$, such that
\[
 \sup_{0<t\leq T}\sup_{z,y\in\R}
 \E\!\left[e^{\theta L_t^0(Z^z)}\mid Z_t^z=y\right]
 \leq C_{T,\theta}.
\]
Consequently,
\begin{equation}\label{eq:bridgelower}
 \E\!\left[e^{-\theta L_t^0(Z^z)}\mid Z_t^z=y\right]
 \geq C_{T,\theta}^{-1}.
\end{equation}
\end{lemma}
\begin{proof}
Let $B_r=z+W_r$ be standard Brownian motion started at $z$. By the Brownian-bridge local-time distribution in \cite{Pitman1999}, for $\ell>0$,
\begin{equation}\label{eq:pitman}
 \PP\bigl(L_t^0(B)>\ell\mid B_t=y\bigr)
 =\exp\!\left[-\frac{(|z|+|y|+\ell)^2-(y-z)^2}{2t}\right]
 \leq e^{-\ell^2/(2t)}.
\end{equation}
Let $\E_0^{z,y}$ denote the expectation under the ordinary Brownian bridge of length $t$ from $z$ to $y$. Using the bound \eqref{eq:pitman}, we obtain a first-moment bound uniform in $z,y$:
\begin{equation}\label{eq:firstmoment}
 \E_0^{z,y}[L_t^0(B)]
 =\int_0^\infty\PP(L_t^0(B)>\ell\mid B_t=y)\,\dd\ell
 \leq\int_0^\infty e^{-\ell^2/(2t)}\,\dd\ell
 =\sqrt{\frac{\pi t}{2}}\leq\sqrt{\frac{\pi T}{2}}.
\end{equation}
Similarly, since $\E_0^{z,y}[e^{\gamma X}]=1+\gamma\int_0^\infty e^{\gamma\ell}\PP(X>\ell)\,\dd\ell$ for $\gamma\geq0$, applying \eqref{eq:pitman} again yields
\begin{align}
 \E_0^{z,y}[e^{\gamma L_t^0(B)}]
 &\leq1+\gamma\int_0^\infty e^{\gamma\ell-\ell^2/(2T)}\dd\ell
 =:A_{\gamma,T}<\infty,\qquad \gamma\geq0.
 \label{eq:A}
\end{align}

Recall that $\Phi(u)=\int_0^u\beta(v)\dd v$, and set
\[
 U(u)=\frac12\bigl(\alpha'(|u|)+\beta(u)^2\bigr),
 \qquad |U(u)|\leq M:=\frac{K+D^2}{2}.
\]
Applying the It\^o--Tanaka formula as in Section~\ref{sec:Malliavin} to $\Phi(B_t)$, we get
\begin{eqnarray*}
 \Phi(B_t)-\Phi(z)&=&\int_0^t\beta(B_r)\dd B_r
 +\tfrac12\int_\R L_t^u(B)\,\Phi''(\dd u)
\\
&=&\int_0^t\beta(B_r)\dd B_r
 +\frac12\int_0^t\alpha'(|B_r|)\dd r+aL_t^0(B).
\end{eqnarray*}
Consequently, using $U(u)=\frac12(\alpha'(|u|)+\beta(u)^2)$, the exact Girsanov density for a Brownian path is
\begin{equation}\label{eq:girs}
 \exp\!\left\{\int_0^t\beta(B_r)\dd B_r-\frac12\int_0^t\beta(B_r)^2\dd r\right\}
 =\exp\!\left\{\Phi(B_t)-\Phi(z)-\int_0^tU(B_r)\dd r-aL_t^0(B)\right\}.
\end{equation}

Since $\beta$ is bounded ($|\beta|\leq D$), Novikov's condition is satisfied:
\[
 \E\!\left[\exp\!\left(\frac12\int_0^t\beta(B_s)^2\dd s\right)\right]
 \leq e^{D^2t/2}<\infty.
\]
Hence the stochastic exponential
\[
 M_t:=\exp\!\left\{\int_0^t\beta(B_r)\dd B_r-\tfrac12\int_0^t\beta(B_r)^2\dd r\right\}
\]
is a $\PP_0^z$-martingale. By Girsanov's theorem \cite[Theorem~VIII.1.4]{RevuzYor}, the measure $\dd\PP_\beta^z=M_t\,\dd\PP_0^z$ makes $\widetilde W_r:=B_r-z-\int_0^r\beta(B_s)\dd s$ a Brownian motion. Under $\PP_\beta^z$, the process $B$ satisfies $\dd B_r=\beta(B_r)\dd r+\dd\widetilde W_r$ started from $z$, which is the SDE \eqref{eq:Z}. Hence $B$ under $\PP_\beta^z$ has the same law as $Z^z$ under $\PP$.

By the Bayes formula for conditional expectations and the Girsanov density \eqref{eq:girs}, for every bounded Borel $h$,
\[
 \E_\beta^z\bigl[h(L_t^0)\mid B_t=y\bigr]
 =\frac{\E_0^z\bigl[h(L_t^0)\,M_t\mid B_t=y\bigr]}
      {\E_0^z\bigl[M_t\mid B_t=y\bigr]}.
\]
Using \eqref{eq:girs}, the factor $M_t=e^{\Phi(B_t)-\Phi(z)-\int_0^tU(B_r)\dd r-aL_t^0(B)}$ on the event $\{B_t=y\}$ has the deterministic part $e^{\Phi(y)-\Phi(z)}$, which cancels in the ratio:
\begin{equation}\label{eq:bridgechange}
 \E_\beta^{z,y}[h(L_t^0)]
 =\frac{\E_0^{z,y}\bigl[h(L_t^0)\,e^{-aL_t^0-\int_0^tU(B_r)\dd r}\bigr]}
      {\E_0^{z,y}\bigl[e^{-aL_t^0-\int_0^tU(B_r)\dd r}\bigr]}.
\end{equation}
Apply \eqref{eq:bridgechange} with $h(L)=e^{\theta L}$, extended from bounded $h$ to this case by monotone convergence (using $h_n(\ell)=\min(e^{\theta\ell},n)$ and letting $n\to\infty$), and use $|U|\leq M$, so $e^{-\int_0^tU\dd r}\leq e^{Mt}$ in the numerator and $e^{-\int_0^tU\dd r}\geq e^{-Mt}$ in the denominator:
\[
 \E_\beta^{z,y}[e^{\theta L_t^0}]
 \leq e^{2Mt}\cdot\frac{\E_0^{z,y}[e^{(\theta+|a|)L_t^0}]}
                        {\E_0^{z,y}[e^{-|a|L_t^0}]}.
\]
For the numerator, \eqref{eq:A} gives $\E_0^{z,y}[e^{(\theta+|a|)L_t^0}]\leq A_{\theta+|a|,T}$.
For the denominator, Jensen's inequality applied to the convex function $x\mapsto e^{-|a|x}$ and the first-moment bound \eqref{eq:firstmoment} gives
\[
 \E_0^{z,y}[e^{-|a|L_t^0}]
 \geq\exp\!\left\{-|a|\,\E_0^{z,y}[L_t^0]\right\}
 \geq e^{-|a|\sqrt{\pi T/2}}.
\]
Combining and using $t\leq T$:
\begin{align*}
 \E_\beta^{z,y}[e^{\theta L_t^0}]
 &\leq e^{2MT+|a|\sqrt{\pi T/2}}\,A_{\theta+|a|,T}=:C_{T,\theta}.
\end{align*}
This bound is independent of $t,z,y$. Finally, Cauchy--Schwarz gives
$$\E[e^{\theta L_t^0}\mid Z_t=y]\E[e^{-\theta L_t^0}\mid Z_t=y]\geq1,$$ proving \eqref{eq:bridgelower}.
\end{proof}

The following corollary translates the bridge moment estimates into uniform two-sided bounds on the conditional Malliavin derivative.
\begin{corollary}\label{cor:D}
For every $T>0$ there are constants $0<d_T\leq D_T<\infty$, depending only on $T,D,K,|a|$, such that for all $z\in\R$, $0<t\leq T$, and almost every $s\in[0,t]$,
\begin{equation}\label{eq:Dcond}
 d_T\leq\E[D_sZ_t^z\mid Z_t^z=y]\leq D_T
 \quad\text{for almost every }y\in\R,
\end{equation}
and
\begin{equation}\label{eq:vcond}
 d_T\leq v_s:=\E[D_sZ_t^z\mid\cF_s]\leq D_T\quad\text{a.s.}
\end{equation}
\end{corollary}
\begin{proof}
Write $C=C_{T,2|a|}$ for the constant of Lemma~\ref{lem:bridge} with $\theta=2|a|$.

Since $D_sZ_t^z$ depends only on the trajectory on $[s,t]$, bounds \eqref{eq:pathwise} hold with the increment $L_t^0-L_s^0$ in place of $L_t^0$:
\[
 e^{-KT-2|a|(L_t^0-L_s^0)}\leq D_sZ_t^z\leq e^{KT+2|a|(L_t^0-L_s^0)}.
\]
Using $L_t^0-L_s^0\leq L_t^0$ and taking conditional expectations, we get
\[
 e^{-KT}\E\bigl[e^{-2|a|L_t^0}\mid Z_t^z=y\bigr]
 \leq\E[D_sZ_t^z\mid Z_t^z=y]
 \leq e^{KT}\E\bigl[e^{2|a|L_t^0}\mid Z_t^z=y\bigr].
\]
Lemma~\ref{lem:bridge} with $\theta=2|a|$ gives $\E[e^{2|a|L_t^0}\mid Z_t^z=y]\leq C$ and $\E[e^{-2|a|L_t^0}\mid Z_t^z=y]\geq C^{-1}$, yielding \eqref{eq:Dcond} with $d_T=e^{-KT}C^{-1}$ and $D_T=e^{KT}C$.

Since $\beta$ is bounded, Girsanov's theorem gives a transition density $q_u(w,y)$ for $Z^w$ at time $u>0$: for every bounded Borel $f$,
\[
 \E[f(Z_u^w)]=\int_\R f(y)\,q_u(w,y)\,\dd y.
\]

Now, consider the increment $L_t^0-L_s^0$. It is a functional of the post-$s$ trajectory $(Z_r^z)_{r\geq s}$, which by the strong Markov property is independent of $\cF_s$ given $Z_s^z$. Hence $L_t^0-L_s^0$ has the same conditional law as $L_{t-s}^0(Z^{Z_s^z})$ given $\cF_s$. Thus:
\begin{equation}\label{eq:markovincr}
 \E\bigl[e^{\theta(L_t^0-L_s^0)}\mid\cF_s\bigr]
 =\int_\R\E\bigl[e^{\theta L_{t-s}^0(Z^{Z_s^z})}\mid Z_{t-s}^{Z_s^z}=y\bigr]\,q_{t-s}(Z_s^z,y)\,\dd y.
\end{equation}
By Lemma~\ref{lem:bridge} with $t-s\leq T$ and starting point $Z_s^z$, the conditional moment in the integrand satisfies
\[
 \E\bigl[e^{\theta L_{t-s}^0(Z^{Z_s^z})}\mid Z_{t-s}^{Z_s^z}=y\bigr]\leq C_{T,\theta}.
\]
Since $\int_\R q_{t-s}(Z_s^z,y)\,\dd y=1$, equation \eqref{eq:markovincr} gives
\[
 \E\bigl[e^{\theta(L_t^0-L_s^0)}\mid\cF_s\bigr]\leq C_{T,\theta}.
\]
Applying this with $\theta=2|a|$ to the upper bound $D_sZ_t^z\leq e^{KT+2|a|(L_t^0-L_s^0)}$, we obtain
\[
 v_s=\E[D_sZ_t^z\mid\cF_s]\leq e^{KT}\,\E\bigl[e^{2|a|(L_t^0-L_s^0)}\mid\cF_s\bigr]\leq e^{KT}C=D_T.
\]

On the other hand, from the lower bound $D_sZ_t^z\geq e^{-KT-2|a|(L_t^0-L_s^0)}$:
\[
 v_s\geq e^{-KT}\,\E\bigl[e^{-2|a|(L_t^0-L_s^0)}\mid\cF_s\bigr].
\]
Using the Cauchy--Schwarz inequality, we can write
\[
 1=\E\bigl[e^{\theta X/2}\cdot e^{-\theta X/2}\mid\cF_s\bigr]^2
 \leq\E\bigl[e^{\theta X}\mid\cF_s\bigr]\cdot\E\bigl[e^{-\theta X}\mid\cF_s\bigr],
\]
hence
\[
 \E\bigl[e^{-2|a|(L_t^0-L_s^0)}\mid\cF_s\bigr]
 \geq\frac{1}{\E[e^{2|a|(L_t^0-L_s^0)}\mid\cF_s]}\geq C^{-1}.
\]
Therefore $v_s\geq e^{-KT}C^{-1}=d_T$, completing the proof of \eqref{eq:vcond}.
\end{proof}

\begin{remark}
When $a=0$ the local-time term disappears from \eqref{eq:Ds}, and one may take directly $d_T=e^{-KT}$ and $D_T=e^{KT}$.
\end{remark}

\subsection{Bounds on the Nourdin--Viens conditional Stein kernel}\label{sec:kernel}
Fix $z\in\R$ and $0<t\leq T$, and set $m_{t,z}=\E[Z_t^z]$ and $F=Z_t^z-m_{t,z}$. Define
\[
 G_{t,z}(r)=\E\bigl[\langle DF,-DL^{-1}F\rangle_{L^2([0,t])}\mid F=r\bigr].
\]
The next proposition establishes the uniform two-sided bounds on the Nourdin--Viens conditional Stein kernel.
\begin{proposition}\label{prop:G}
Under \eqref{eq:ass}, uniformly in $z\in\R$ and $0<t\leq T$,
\begin{equation}\label{eq:Gbound}
 d_T^2t\leq G_{t,z}(F)\leq D_T^2t\qquad\text{a.s.}
\end{equation}
\end{proposition}
\begin{proof}
Since $F=Z_t^z-m_{t,z}$ and $D_sF=D_sZ_t^z$, Malliavin differentiability $F\in\mathbb{D}^{1,2}$ follows directly from \cite[Theorem~3.1 and Proposition~3.2]{Banos2017}, which provides $Z_t^z\in\mathbb{D}^{1,2}$ with derivative given by \eqref{eq:Ds}. From \eqref{eq:pathwise},
\[
 D_sZ_t^z\leq e^{KT+2|a|L_t^0(Z^z)},
\]
so $\E[\|DF\|_{L^2([0,t])}^2]\leq t\,e^{2KT}\E[e^{4|a|L_t^0}]<\infty$ by Lemma~\ref{lem:bridge} with $\theta=4|a|$. This gives the required square-integrability. The same pathwise lower bound $D_sZ_t^z>0$ a.s.\ shows $\|DF\|_{L^2([0,t])}>0$ a.s., which by the Bouleau--Hirsch criterion~\cite{Nualart2006} implies that $F$ has a density $p_F$.

We may now apply Lemma~\ref{lem:CO}, since $F$ is $\mathcal{F}_t$-measurable, $F$ is centered, and $p_F$ exists. It gives, for $p_F$-almost every $r$,
\begin{equation}\label{eq:GCO}
 G_{t,z}(r)
 =\E\!\left[\langle DF,-DL^{-1}F\rangle_{L^2([0,t])}\mid F=r\right]
 =\E\!\left[\int_0^tD_sZ_t^z\,v_s\,\dd s\;\middle|\;F=r\right],
\end{equation}
where $v_s=\E[D_sZ_t^z\mid\mathcal{F}_s]$.

Now, since $F=Z_t^z-m_{t,z}$, conditioning on $F=r$ is the same as conditioning on $Z_t^z=r+m_{t,z}=:y$. The bounds of Corollary~\ref{cor:D} are stated in terms of conditioning on $Z_t^z=y$, so they apply directly: for $p_F$-almost every $r$ and Lebesgue-almost every $s\in[0,t]$,
\begin{equation}\label{eq:condshift}
 d_T\leq\E[D_sZ_t^z\mid F=r]\leq D_T.
\end{equation}
Since
\[
 \E\!\left[\int_0^t|D_sZ_t^z|\,\dd s\right]
 \leq\sqrt{t}\,\bigl(\E\|DZ_t^z\|_{L^2([0,t])}^2\bigr)^{1/2}<\infty,
\]
integrating over $s\in[0,t]$ and using Fubini's theorem, we obtain
\[
 d_T\,t\leq\int_0^t\E[D_sZ_t^z\mid F=r]\,\dd s\leq D_T\,t,\quad\text{for }p_F\text{-a.e.\ }r.
\]
We now establish the bounds.

Using \eqref{eq:GCO}, the upper bound $v_s\leq D_T$ from \eqref{eq:vcond}, and then \eqref{eq:condshift}:
$$
 G_{t,z}(r)
 =\E\!\left[\int_0^tD_sZ_t^z\,v_s\,\dd s\;\middle|\;F=r\right]
 \leq D_T\int_0^t\E[D_sZ_t^z\mid F=r]\,\dd s \leq D_T^2\,t,
$$
for $p_F$-almost every $r$.

On the other hand, since $D_sZ_t^z>0$ a.s.\ and $v_s\geq d_T>0$ a.s.\ (from \eqref{eq:vcond}), the integrand is positive. Using $v_s\geq d_T$ and then \eqref{eq:condshift}:
$$
 G_{t,z}(r)
 =\E\!\left[\int_0^tD_sZ_t^z\,v_s\,\dd s\;\middle|\;F=r\right]
 \geq d_T\int_0^t\E[D_sZ_t^z\mid F=r]\,\dd s \geq d_T^2\,t,
$$
for $p_F$-almost every $r$.

Thus, we obtain $d_T^2t\leq G_{t,z}(r)\leq D_T^2t$ for $p_F$-almost every $r$, which is equivalent to \eqref{eq:Gbound} holding almost surely (since $G_{t,z}(F)$ is a function of the random variable $F$).
\end{proof}

\section{Gaussian density bounds and proof of Theorem~\ref{thm:main}}\label{sec:main}
\subsection{Density bounds for the full-line diffusion}
\begin{proposition}\label{prop:q}
The full-line diffusion $Z^z$ has a transition density $q_t(z,\cdot)$ such that for every $T>0$ there are constants $0<c_T\leq C_T$ and $a_T,A_T>0$ with
\begin{equation}\label{eq:qbound}
 \frac{c_T}{\sqrt t}e^{-A_T(y-z)^2/t}
 \leq q_t(z,y)\leq\frac{C_T}{\sqrt t}e^{-a_T(y-z)^2/t},
 \quad z\in\R,\quad\text{a.e.\ }y\in\R,\quad0<t\leq T.
\end{equation}
\end{proposition}
\begin{proof}
Set $\lambda=d_T^2t$ and $\Lambda=D_T^2t$; these are uniform lower and upper bounds on $G_{t,z}(F)$ by Proposition~\ref{prop:G}. The uniform lower bound $G_{t,z}(F)\geq\lambda>0$ a.s.\ implies, by \cite[Corollary~3.3]{NourdinViens2009}, that the support of the law of $F$ is all of $\R$. Applying \cite[Corollary~3.5]{NourdinViens2009} and bounding the normalization constant as in Section~\ref{sec:NVmethod}, we obtain
\[
 \frac{\lambda}{\Lambda\sqrt{2\pi\Lambda}}
 e^{-r^2/(2\lambda)}
 \leq p_F(r)\leq
 \frac{\Lambda}{\lambda\sqrt{2\pi\lambda}}
 e^{-r^2/(2\Lambda)},
 \quad\text{for a.e. }r\in\R.
\]

Since $Z_t^z=z+W_t+\int_0^t\beta(Z_r^z)\dd r$ and $\norm\beta_\infty\leq D$,
\[
 |m_{t,z}-z|\leq Dt.
\]
Using
\[
 (y-m_{t,z})^2\leq2(y-z)^2+2D^2t^2,
 \qquad (y-m_{t,z})^2\geq\tfrac12(y-z)^2-D^2t^2,
\]
we obtain \eqref{eq:qbound} for almost every $y$, with constants depending only on $T,D,K,|a|$.
\end{proof}

\subsection{Proof of Theorem~\ref{thm:main}}
\begin{proof}
Fix $x\geq0$, $0<t\leq T$ and $y>0$. By Proposition~\ref{prop:q}, $Z_t^{H(x)}$ has a density, so $\PP(Z_t^{H(x)}=0)=0$, and hence $\PP(X_t^x=0)=\PP(J(|Z_t^{H(x)}|)=0)=\PP(Z_t^{H(x)}=0)=0$.

We now compute the distribution function of $X_t^x$. By the law equivalence~\eqref{eq:foldlaw} and the fact that $J(|v|)\leq y$ if and only if $|v|\leq H(y)$,
\[
 \PP(X_t^x\leq y)
 =\PP\bigl(J\bigl(|Z_t^{H(x)}|\bigr)\leq y\bigr)
 =\PP\bigl(|Z_t^{H(x)}|\leq H(y)\bigr)
 =\int_{-H(y)}^{H(y)}q_t(H(x),v)\,\dd v.
\]
Differentiating in $y$ and using $H'(y)=1/\sigma(y)$, we obtain the density
\begin{equation}\label{eq:fold}
 p_t(x,y)=\frac{q_t(H(x),H(y))+q_t(H(x),-H(y))}{\sigma(y)}.
\end{equation}
For $x\geq0$ and $y>0$, we have the two bi-Lipschitz comparisons
\begin{equation}\label{eq:pm}
 \frac{|y\pm x|}{\overline\sigma}\leq
 |H(y)\pm H(x)|\leq\frac{|y\pm x|}{\underline\sigma}.
\end{equation}
For the plus sign, this follows from the bounds on $H(u)$ for $u\geq0$; for the minus sign, it is \eqref{eq:bi}.
Applying the upper bound \eqref{eq:qbound} to both terms in \eqref{eq:fold} and using \eqref{eq:pm},
\[
 p_t(x,y)\leq\frac{C_T}{\underline\sigma\sqrt t}
 \left(e^{-a_T(y-x)^2/(\overline\sigma^2t)}
 +e^{-a_T(y+x)^2/(\overline\sigma^2t)}\right).
\]
Choosing $\nu_T=\overline\sigma^2/(2a_T)$ and absorbing the Gaussian normalization into $M_T$ yields the upper inequality in \eqref{eq:main}. Likewise, keeping both terms of the lower bound,
\[
 p_t(x,y)\geq\frac{c_T}{\overline\sigma\sqrt t}
 \left(e^{-A_T(y-x)^2/(\underline\sigma^2t)}
 +e^{-A_T(y+x)^2/(\underline\sigma^2t)}\right).
\]
Choose $\kappa_T=\underline\sigma^2/(2A_T)$ and adjust the constant to obtain the lower inequality in \eqref{eq:main}, holding for almost every $y>0$. The proof is complete.
\end{proof}

\end{document}